\documentclass[11pt,a4paper]{article}
\usepackage[T1]{fontenc}
\usepackage[utf8]{inputenc}
\usepackage{amsmath,amssymb,amsthm,mathtools}
\usepackage{authblk,enumitem}
\usepackage{geometry}
\usepackage{hyperref}
\hypersetup{colorlinks=true,linkcolor=blue,citecolor=blue,urlcolor=blue}

\newtheorem{theorem}{Theorem}[section]
\newtheorem{proposition}[theorem]{Proposition}
\newtheorem{lemma}[theorem]{Lemma}

\theoremstyle{definition}
\newtheorem{definition}[theorem]{Definition}
\theoremstyle{remark}
\newtheorem{remark}[theorem]{Remark}

\numberwithin{equation}{section}
\allowdisplaybreaks[2]
\setlist[enumerate]{itemsep=2pt,topsep=4pt}

\renewcommand{\d}{\mathrm{d}}
\newcommand{\N}{\mathbb N}

\newcommand{\Li}{\operatorname{Li}_2}
\newcommand{\dimH}{\dim_{\mathrm H}}

\title{Exceptional sets with prescribed growth of digits in $r$-generalized continued fractions}

\author{Alexandru Ionel Toma}
\affil{Faculty of Applied Sciences, National University of Science and Technology POLITEHNICA Bucharest, Splaiul Independentei 313, 060042 Bucharest, Romania\\
e-mail: \href{mailto:toma.alexandru87@yahoo.com}{toma.alexandru87@yahoo.com}}
\date{}

\begin{document}
\maketitle

\begin{abstract}
The $r$-generalized continued fraction expansions, $r>0$, form a one-parameter family that contains the regular continued fraction expansion as the case $r=1$. Let $S_n(x)$ and $L_n(x)$ denote the sum and the maximum of the first $n$ digits of the expansion of $x$, and $q_n(x)$ the $n$-th denominator. We prove that, for every $r>0$ and every $\alpha\in[0,\infty]$, each of the four sets on which $S_n/(n\log n)$, $L_n\log\log n/n$, $L_n\log n\log\log n/(S_n-L_n)$ or $L_n\log\log n/\log q_n$ tends to $\alpha$ has full Hausdorff dimension and Lebesgue measure zero. For the latter we establish the analogue of Philipp's theorem on a conjecture of Erd\H{o}s: for almost every $x$, the lower limit of $L_n\log\log n/n$ equals $1/\log(1+r)$. The dimension results are derived from a general insertion principle: inserting digits into the expansions of numbers with bounded digits does not lower the Hausdorff dimension, provided the inserted digits are sparse and their total logarithmic size grows sublinearly. The inserted digits may depend on the preceding ones, and the principle also covers $r>1$, where the underlying map contracts near $x=1$. Our results extend theorems of Philipp, of Wu and Xu and of Zhang and L\"u from regular continued fractions to the whole family, and parallel recent work on $\vartheta$-expansions.
\end{abstract}



\section{Introduction}\label{sec:intro}

\subsection{Background}
For $r>0$, the $r$-generalized continued fraction ($r$-GCF) expansion \cite{Sanchez} is generated by the map $T_r(x)=\frac{1-x}{rx}-\lfloor\frac{1-x}{rx}\rfloor$ on $(0,1]$, $T_r(0)=0$. Every $x$ in the set $\Omega_r$ of points whose $T_r$-orbit never hits $0$ has an infinite expansion
\[
x=\cfrac{1}{1+a_1r+\cfrac{r}{1+a_2r+\cfrac{r}{1+a_3r+\ddots}}},\qquad a_n=a_n(x)\in\N_0=\{0,1,2,\ldots\},
\]
and $[0,1]\setminus\Omega_r$ is countable. For $r=1$ this is the regular continued fraction (RCF) expansion with every partial quotient lowered by one. The map $T_r$ preserves the measure $\d G_r=\frac{r}{\log(1+r)}\frac{\d x}{1+rx}$, which is equivalent to Lebesgue measure $\lambda$. We write
\[
S_n(x)=\sum_{k=1}^na_k(x),\qquad L_n(x)=\max_{1\le k\le n}a_k(x),
\]
and $q_n(x)=q_{r,n}(x)$ for the denominators of the convergents, defined by $q_{-1}=0$, $q_0=1$, $q_n=(1+a_nr)q_{n-1}+rq_{n-2}$.

The metrical theory of the expansion was developed in \cite{TS1,T}, and the typical behavior of these quantities is known \cite{Sanchez,T}:
\begin{enumerate}[label=(\roman*)]
\item by Khinchin's weak law, $S_n/(n\log n)\to1/\log(1+r)$ in $\lambda$-measure, but by a theorem of Philipp, $\limsup_nS_n/(n\log n)=\infty$ almost everywhere;
\item by the Diamond--Vaaler law, proved in \cite{DiamondVaaler} for $r=1$, $(S_n-L_n)/(n\log n)\to1/\log(1+r)$ almost everywhere;
\item by the L\'evy-type theorem, $\log q_n/n\to\ell_r=-\Li(-r)/\log(1+r)$ almost everywhere, where $\Li$ is the dilogarithm.
\end{enumerate}
In \cite[Section~9]{T} it was asked how large the sets of numbers with atypical relative growth of the digits are. The companion paper \cite{T1} treats numbers with bounded digits and numbers with large digits. In this
paper we study the level sets of the four ratios in (i)--(iii) and of
\(L_n\log\log n/n\), and we determine the lower limit of the last ratio
almost everywhere (Theorem~\ref{thm:EP}).

For RCF expansions, Wu and Xu \cite{WuXu} showed that the level sets of $L_n\log\log n/n$ have full Hausdorff dimension, and Zhang and L\"u \cite{ZhangLu} showed the same for the relative growth rate $L_n\log n\log\log n/(S_n-L_n)$. Takahasi \cite{Takahasi} proved the analogue of the theorem of Wu and Xu for a large class of infinite parabolic iterated function systems. For $\vartheta$-expansions, analogous results were obtained by Sebe, Lascu and Selmi \cite{SLS-JGA,SLS-PM}, who also compared $L_n$ with $\log q_n$, and by Rusu and Sebe \cite{RS}. Level sets of sums of partial quotients were studied, among others, in \cite{WuXu2,Xu08,LiaoRams}. The dimension estimates in these references are obtained by inserting large digits at sparse positions into the expansion of a point with bounded digits and by estimating the inverse of the resulting insertion map.
We state this argument once for the $r$-GCF expansion, as Theorem~\ref{thm:insertion}, and apply it in Section~\ref{sec:proofs} and in Section~\ref{sec:concl}.
The formulation
allows the inserted digits to depend on the preceding digits. This dependence is used in the proof of Theorem~\ref{thm:q}. It also covers \(r>1\), where the branch of \(T_r\) with digit \(0\) is not a contraction.

\subsection{Main results}
For $\gamma,\eta,\alpha\in[0,\infty]$ let
\begin{align*}
A_r(\gamma)&=\Big\{x\in\Omega_r:\ \lim_{n\to\infty}\frac{S_n(x)}{n\log n}=\lim_{n\to\infty}\frac{S_n(x)-L_n(x)}{n\log n}=\gamma\Big\},\\
\Lambda_r(\eta)&=\Big\{x\in\Omega_r:\ \lim_{n\to\infty}\frac{L_n(x)\log\log n}{n}=\eta\Big\},\\
Z_r(\alpha)&=\Big\{x\in\Omega_r:\ \lim_{n\to\infty}\frac{L_n(x)\log n\log\log n}{S_n(x)-L_n(x)}=\alpha\Big\},\\
J_r(\alpha)&=\Big\{x\in\Omega_r:\ \lim_{n\to\infty}\frac{L_n(x)\log\log n}{\log q_n(x)}=\alpha\Big\}.
\end{align*}
In the definition of $Z_r(\alpha)$ we only consider points with at least two nonzero digits, so that $S_n(x)>L_n(x)$ for all large $n$; the remaining points of $\Omega_r$ form a countable set.

\begin{theorem}\label{thm:sums}
For every $r>0$ and every $\gamma\in[0,\infty]$, $\dimH A_r(\gamma)=1$.
\end{theorem}

\begin{theorem}\label{thm:wuxu}
For every $r>0$ and every $\eta\in[0,\infty]$, $\dimH\Lambda_r(\eta)=1$.
\end{theorem}

\begin{theorem}\label{thm:zhanglu}
For every $r>0$ and every $\alpha\in[0,\infty]$, $\dimH Z_r(\alpha)=1$.
\end{theorem}

\begin{theorem}\label{thm:q}
For every $r>0$ and every $\alpha\in[0,\infty]$, $\dimH J_r(\alpha)=1$.
\end{theorem}

Theorem~\ref{thm:q} with a limit implies the corresponding statements with $\liminf$ and with $\limsup$. For $\vartheta$-expansions, the growth of the largest digit relative to the convergence rate was studied in \cite{SLS-JGA}.

For regular continued fractions, Philipp \cite{Philipp76} proved a conjecture of Erd\H{o}s: the lower limit of $L_n\log\log n/n$ equals $1/\log2$ almost everywhere. The analogue for $\vartheta$-expansions was proved by Sebe, Lascu and Selmi \cite[Theorem~5.2]{SLS-EV}. We prove it for the whole $r$-GCF family.

\begin{theorem}[Erd\H{o}s--Philipp law]\label{thm:EP}
For every $r>0$ and almost every $x$,
\[
\liminf_{n\to\infty}\frac{L_n(x)\log\log n}{n}=\frac1{\log(1+r)} .
\]
\end{theorem}

The proof combines the exponential $\psi$-mixing of the digits \cite[Theorem~1.1]{T} with a uniform estimate for the distribution of the largest of $n$ consecutive digits (Lemma~\ref{lem:max}); this estimate also gives the analogue $G_r(L_n<ny)\to\exp(-1/(y\log(1+r)))$, $y>0$, of Galambos's limit law \cite{Galambos72}. Together with (i)--(iii), Theorem~\ref{thm:EP} determines the Lebesgue measure of the sets in Theorems~\ref{thm:sums}--\ref{thm:q}.

\begin{proposition}\label{prop:null}
Let $r>0$. For almost every $x$,
\[
\liminf_{n\to\infty}\frac{L_n(x)\log n\log\log n}{S_n(x)-L_n(x)}=1
\qquad\text{and}\qquad
\liminf_{n\to\infty}\frac{L_n(x)\log\log n}{\log q_n(x)}=-\frac1{\Li(-r)},
\]
while the upper limits of these two ratios and of $L_n\log\log n/n$ are infinite. Moreover, the sets $A_r(\gamma)$, $\Lambda_r(\eta)$, $Z_r(\alpha)$ and $J_r(\alpha)$ have Lebesgue measure zero for all $\gamma,\eta,\alpha\in[0,\infty]$.
\end{proposition}

Thus each of the sets in Theorems~\ref{thm:sums}--\ref{thm:q} is a Lebesgue null set of full Hausdorff dimension. For $r=1$ the second lower limit in Proposition~\ref{prop:null} equals $12/\pi^2$.

By Theorem~\ref{thm:EP} and Proposition~\ref{prop:null}, for almost every $x$ the lower limit of $L_n\log\log n/n$ equals $1/\log(1+r)$ and the upper limit is infinite. Prescribing both limits leads again to sets of full Hausdorff dimension. For $0\le\eta_1\le\eta_2\le\infty$ let
\[
\Lambda_r(\eta_1,\eta_2)=\Big\{x\in\Omega_r:\ \liminf_{n\to\infty}\frac{L_n(x)\log\log n}{n}=\eta_1,\ \limsup_{n\to\infty}\frac{L_n(x)\log\log n}{n}=\eta_2\Big\},
\]
so that $\Lambda_r(\eta,\eta)=\Lambda_r(\eta)$.

\begin{proposition}\label{prop:liminf}
For every $r>0$ and all $0\le\eta_1\le\eta_2\le\infty$, $\dimH\Lambda_r(\eta_1,\eta_2)=1$. The set $\Lambda_r(1/\log(1+r),\infty)$ has full Lebesgue measure, and all the other sets $\Lambda_r(\eta_1,\eta_2)$ are Lebesgue null.
\end{proposition}

\subsection{The insertion principle}
For $M\in\N_0$ let $E_r(M)=\{x\in\Omega_r: a_n(x)\le M\ \text{for all }n\}$. By \cite[Theorem~1.1 and Corollary~1.2]{T1},
\begin{equation}\label{eq:jarnik}
\dimH E_r(M)\ \ge\ 1-\frac{\log\big(1+\frac{1+r}{(M+1)r}\big)}{\log(1+\frac1r)}\ \xrightarrow[M\to\infty]{}\ 1 .
\end{equation}

A finite sequence of digits is called a word; $\N_0^*$ denotes the set of words, including the empty word, and $|w|$ is the length of $w\in\N_0^*$.

\begin{definition}\label{def:rule}
Let $M\in\N_0$. An \emph{insertion rule} is a sequence of maps $\beta_n:\{0,\ldots,M\}^n\to\N_0^*$, $n\ge1$. For $x\in E_r(M)$ with digits $b=(b_1,b_2,\ldots)$ write $\beta_n(x)=\beta_n(b_1,\ldots,b_n)$, and let $f(x)\in\Omega_r$ be the point whose digit sequence is the concatenation
\[
b_1\,\beta_1(x)\,b_2\,\beta_2(x)\,b_3\,\beta_3(x)\cdots
\]
(it exists and is unique by Lemma~\ref{lem:prelim}(e)). Put
\[
\ell_n=\sup_{x\in E_r(M)}\sum_{i=1}^n|\beta_i(x)|,\qquad
\Delta_n=\sup_{x\in E_r(M)}\sum_{i=1}^n\ \sum_{d\in\beta_i(x)}\log(1+d),
\]
where the inner sum runs over the letters of $\beta_i(x)$, with multiplicity.
\end{definition}

\begin{theorem}[Insertion principle]\label{thm:insertion}
Let $r>0$, $M\in\N_0$, and let $(\beta_n)$ be an insertion rule with
\begin{equation}\label{eq:H}
\ell_n=o(n)\qquad\text{and}\qquad \Delta_n=o(n)\qquad(n\to\infty).
\end{equation}
Then $f$ is injective, and for every $\varepsilon>0$ there is $C_\varepsilon$ such that
\begin{equation}\label{eq:holder}
|x-y|\le C_\varepsilon\,|f(x)-f(y)|^{1/(1+\varepsilon)},\qquad x,y\in E_r(M).
\end{equation}
Consequently $\dimH f(E_r(M))\ge\dimH E_r(M)$.
\end{theorem}

For instance, \eqref{eq:H} holds if at most $o(n/\log n)$ digits are inserted among the first $n$ positions and each of them is bounded by a fixed power of $n$; this is the situation in all our applications.

\subsection{Organization}
Section~\ref{sec:prelim} recalls the properties of cylinders that we need. Theorem~\ref{thm:insertion} is proved in Section~\ref{sec:insertion}. Theorems~\ref{thm:sums}--\ref{thm:q} and Proposition~\ref{prop:liminf} are proved in Section~\ref{sec:proofs}, by choosing suitable insertion rules, and Theorem~\ref{thm:EP} and Proposition~\ref{prop:null} in Section~\ref{sec:null}, which can be read independently of Sections~\ref{sec:prelim}--\ref{sec:proofs}. Section~\ref{sec:concl} compares our results with faster growth rates of $S_n$ and lists some open problems.

\section{Preliminaries}\label{sec:prelim}

Fix $r>0$. For $k\in\N_0$ let $u_k(t)=\frac1{1+kr+rt}$, $t\in[0,1]$, and for a word $w=(k_1,\ldots,k_n)$ let $\chi_w=u_{k_1}\circ\cdots\circ u_{k_n}$, $\chi_\varnothing=\mathrm{id}$. Since $a_1(x)=\lfloor\frac{1-x}{rx}\rfloor$ and $T_rx=\frac{1-x}{rx}-a_1(x)$, every $x\in(0,1]$ satisfies $x=u_{a_1(x)}(T_rx)$; conversely, if $0\le t<1$, then $a_1(u_k(t))=k$ and $T_ru_k(t)=t$. Note that $0,1\notin\Omega_r$, as $T_r1=0$, and that $[0,1]\setminus\Omega_r=\bigcup_{j\ge0}T_r^{-j}\{0\}$ is countable, since every point has countably many preimages under $T_r$. Let $q_j=q_j(w)$, $-1\le j\le n$, be the denominators attached to $w$ by the recursion above, and write $q(w)=q_n(w)$. The cylinder of $w$ is
\[
I(w)=\{x\in\Omega_r:\ a_i(x)=k_i,\ 1\le i\le n\},
\]
and $|I(w)|$ denotes its length (diameter). The following elementary facts are also proved in \cite[Section~2]{T1}; for completeness we include short proofs.

\begin{lemma}\label{lem:prelim}
Let $w$ be a word of length $n$.
\begin{enumerate}[label=\upshape(\alph*)]
\item $|\chi_w'(t)|=r^n/(q_n+rtq_{n-1})^2$, and $I(w)$ is contained in the interval with endpoints $\chi_w(0)$, $\chi_w(1)$, which has length
\[
|I(w)|=\int_0^1|\chi_w'(t)|\,\d t=\frac{r^n}{q_n(q_n+rq_{n-1})} .
\]
The set $\chi_w((0,1))\setminus I(w)$ is countable, and $I(w)\cap I(w')=\varnothing$ if $|w'|=n$ and $w'\ne w$.
\item $q_{n-1}\le q_n\le(1+(k_n+1)r)q_{n-1}$ and $q_n\ge(1+r)^{\lfloor n/2\rfloor}$.
\item $(1+r)^{-2}|\chi_w'(t)|\le|I(w)|\le(1+r)^2|\chi_w'(t)|$ for all $t\in[0,1]$, and $|I(w)|\le(1+r)\big(\frac r{1+r}\big)^n$.
\item For $k\in\N_0$, $\dfrac{r}{(1+kr)(1+(k+2)r)}\le\dfrac{|I(wk)|}{|I(w)|}\le\dfrac{r(1+r)}{(1+kr)(1+(k+1)r)}$.
\item Every sequence in $\N_0^{\N}$ is the digit sequence of exactly one point of $\Omega_r$.
\item Let $v$ be a word of length $m$, $k\ne k'$, $x\in I(vk)$ and $y\in I(vk')$. If $a_{m+2}(x)\le D$ and $a_{m+3}(x)\le D$, then
\[
|x-y|\ge\kappa_D(1+r)^{-2}|I(vk)|,\qquad \kappa_D=\frac{\min\{1,r\}}{1+(D+2)r}.
\]
\end{enumerate}
\end{lemma}

\begin{proof}
By induction, $q_j>0$ and $q_{j-1}\le q_j$ for $0\le j\le n$: indeed $q_{-1}=0<q_0=1$, and the recursion gives $q_j\ge q_{j-1}$, as $q_{j-2}\ge0$.

(a) Let $M_k=\left(\begin{smallmatrix}0&1\\ r&1+kr\end{smallmatrix}\right)$. Then $u_k$ is the M\"obius transformation associated with $M_k$, and $\chi_w$ is the one associated with $P=M_{k_1}\cdots M_{k_n}$. We have $\det P=(-r)^n$, and by induction on $n$ the second row of $P$ is $(rq_{n-1},q_n)$. Consequently, $\chi_w$ is strictly monotone on $[0,1]$, and
\[
\chi_w'(t)=\frac{(-r)^n}{(q_n+rq_{n-1}t)^2},\qquad \chi_w(1)-\chi_w(0)=\frac{(-r)^n}{q_n(q_n+rq_{n-1})} .
\]
Next, $I(w)=\chi_w(\Omega_r)$. If $x\in I(w)$, then $x=\chi_w(T_r^nx)$ by $n$ applications of the identity $x=u_{a_1(x)}(T_rx)$, and $T_r^nx\in\Omega_r$. Conversely, let $t\in\Omega_r$ and $t_j=\chi_{k_{j+1}\cdots k_n}(t)$, $0\le j\le n$. Since $t\in(0,1)$ and $u_k((0,1))\subset(0,1)$, all $t_j$ lie in $(0,1)$, and $t_j=u_{k_{j+1}}(t_{j+1})$ gives $a_1(t_j)=k_{j+1}$ and $T_rt_j=t_{j+1}$. Thus $x=t_0$ has the digits $k_1,\ldots,k_n$, $T_r^jx\ne0$ for $j<n$ and $T_r^nx=t\in\Omega_r$, so $x\in I(w)$.

As $[0,1]\setminus\Omega_r$ is countable, $\Omega_r$ is dense in $[0,1]$, so $I(w)=\chi_w(\Omega_r)$ is dense in the interval $\chi_w([0,1])$. Its diameter is therefore $|\chi_w(1)-\chi_w(0)|=\int_0^1|\chi_w'(t)|\,\d t$, and $\chi_w((0,1))\setminus I(w)=\chi_w((0,1)\setminus\Omega_r)$ is countable. Cylinders of distinct words of the same length are disjoint, because the digits of a point are uniquely determined.

(b) The first inequality was proved above, and inserting $q_{n-2}\le q_{n-1}$ into the recursion gives the second. For $n\ge2$ we have $q_n\ge q_{n-1}+rq_{n-2}\ge(1+r)q_{n-2}$; together with $q_0=1\le q_1$ this gives $q_n\ge(1+r)^{\lfloor n/2\rfloor}$.

(c) For $t\in[0,1]$ we have $q_n\le q_n+rq_{n-1}t\le(1+r)q_n$, so by (a)
\[
\frac{r^n}{(1+r)^2q_n^2}\le|\chi_w'(t)|\le\frac{r^n}{q_n^2},\qquad \frac{r^n}{(1+r)q_n^2}\le|I(w)|\le\frac{r^n}{q_n^2} .
\]
This gives the first claim, and the second follows from $q_n^2\ge(1+r)^{2\lfloor n/2\rfloor}\ge(1+r)^{n-1}$.

(d) Let $s=rq_{n-1}/q_n\in[0,r]$. Since $q_{n+1}(wk)=(1+kr+s)q_n$, (a) gives
\[
\frac{|I(wk)|}{|I(w)|}=\frac{r(1+s)}{(1+kr+s)(1+(k+1)r+s)} .
\]
The upper bound follows from $s\ge0$ and $1+s\le1+r$, the lower bound from $1+kr+s\le(1+kr)(1+s)$ and $s\le r$.

(e) Let $(k_j)_{j\ge1}\in\N_0^{\N}$ and $w_n=k_1\cdots k_n$. The intervals $\chi_{w_n}([0,1])$ are nested, since $\chi_{w_{n+1}}=\chi_{w_n}\circ u_{k_{n+1}}$, and their lengths tend to $0$ by (a) and (c). Let $x$ be their common point, and write $x=\chi_{w_n}(t_n)$ with $t_n\in[0,1]$. By injectivity of $\chi_{w_n}$, $t_n=u_{k_{n+1}}(t_{n+1})$, so $t_n\in(0,1]$ for every $n\ge0$, and then $t_n<1$ because $t_{n+1}>0$. As in the proof of (a), $a_{n+1}(x)=a_1(t_n)=k_{n+1}$ and $T_r^nx=t_n\ne0$ for all $n\ge0$, so $x\in\Omega_r$ has the prescribed digits. By (a), every point of $\Omega_r$ with these digits lies in all the intervals $\chi_{w_n}([0,1])$, which proves uniqueness.

(f) By (a), $x=\chi_{vk}(t)$ with $t=T_r^{m+1}x\in(0,1)$, and $y\in\chi_{vk'}([0,1])$. Since $\chi_v$ is injective and $u_{k'}([0,1])$ is disjoint from $u_k((0,1))$, the point $y$ does not lie in the open interval $\chi_{vk}((0,1))$. By the mean value theorem and (c),
\[
|x-y|\ge\min\big\{|\chi_{vk}(t)-\chi_{vk}(0)|,\,|\chi_{vk}(t)-\chi_{vk}(1)|\big\}\ge(1+r)^{-2}|I(vk)|\min\{t,1-t\}.
\]
Let $j=a_{m+2}(x)$ and $t'=T_rt\in(0,1)$, so that $t=u_j(t')$. Then $t>u_j(1)\ge1/(1+(D+1)r)\ge\kappa_D$. On the other hand, $1-t=z/(1+z)$ with $z=jr+rt'$. If $j\ge1$, then $z\ge r$; if $j=0$, then $t'>u_{j'}(1)\ge1/(1+(D+1)r)$, where $j'=a_{m+3}(x)$. In both cases $z\ge r/(1+(D+1)r)$, and therefore $1-t\ge r/(1+(D+2)r)\ge\kappa_D$.
\end{proof}

\begin{lemma}[Inserting one digit]\label{lem:insert}
For all words $u,v$ and every $k\in\N_0$,
\[
(1+r)^{-8}\,\frac{r}{(1+kr)^2}\ \le\ \frac{|I(ukv)|}{|I(uv)|}\ \le\ (1+r)^{6}\,\frac{r}{(1+kr)^2}.
\]
\end{lemma}

\begin{proof}
Fix $t\in[0,1]$. By the chain rule,
\[
\frac{|\chi_{ukv}'(t)|}{|\chi_{uv}'(t)|}=|u_k'(\chi_v(t))|\cdot\frac{|\chi_u'(u_k(\chi_v(t)))|}{|\chi_u'(\chi_v(t))|}.
\]
The first factor lies between $\frac{r}{(1+(k+1)r)^2}$ and $\frac r{(1+kr)^2}$, and the second between $(1+r)^{-2}$ and $(1+r)^2$ by Lemma~\ref{lem:prelim}(a),(b) (the ratio of the extreme values of $|\chi_u'|$ is at most $(1+r)^2$). Applying Lemma~\ref{lem:prelim}(c) to $ukv$ and to $uv$, we get
\[
(1+r)^{-6}\frac{r}{(1+(k+1)r)^2}\le\frac{|I(ukv)|}{|I(uv)|}\le(1+r)^{6}\frac{r}{(1+kr)^2},
\]
and $1+(k+1)r\le(1+r)(1+kr)$.
\end{proof}

\section{Proof of the insertion principle}\label{sec:insertion}

Let $M$ and $(\beta_n)$ be as in Theorem~\ref{thm:insertion}. For $n\ge1$ let
\[
\bar d_n=\sup_{x\in E_r(M)}\max\{d:\ d\text{ a letter of }\beta_n(x)\},
\]
with $\max\varnothing=0$. Then $\log(1+\bar d_n)\le\Delta_n$; in particular, by \eqref{eq:H}, $\ell_n$, $\Delta_n$ and $\bar d_n$ are finite for every $n$.

\emph{Injectivity.} Let $c_1c_2\ldots$ be the digit sequence of $f(x)$. Then $b_1=c_1$; if $b_1,\ldots,b_j$ are known, then so is $\beta_j(x)$, hence its length, and $b_{j+1}$ is the next letter of $c_1c_2\ldots$. Thus $x$ is determined by $f(x)$.

\emph{H\"older estimate.} Let $x\ne y$ in $E_r(M)$ with digit sequences $b$ and $b'$, and let $n\ge0$ be the length of their longest common prefix, so that $b_{n+1}\ne b'_{n+1}$. Put
\[
W=b_1\beta_1(x)b_2\beta_2(x)\cdots b_n\beta_n(x),\qquad N=|W| .
\]
Since $\beta_i$ depends only on $b_1,\ldots,b_i$, the digit sequence of $f(y)$ also begins with $W$, so $f(x)\in I(Wb_{n+1})$ and $f(y)\in I(Wb'_{n+1})$. The digits of $f(x)$ in positions $N+2$ and $N+3$ are letters of $\beta_{n+1}(x)$, or $b_{n+2}$, or letters of $\beta_{n+2}(x)$, or $b_{n+3}$; hence they are at most
\[
D_n:=\max\{M,\bar d_{n+1},\bar d_{n+2}\}.
\]
By Lemma~\ref{lem:prelim}(f) and (d),
\[
|f(x)-f(y)|\ge\kappa_{D_n}(1+r)^{-2}|I(Wb_{n+1})|\ge\kappa_{D_n}(1+r)^{-2}\frac{r}{(1+Mr)(1+(M+2)r)}\,|I(W)| .
\]
The word $W$ is obtained from $b_1\cdots b_n$ by inserting at most $\ell_n$ letters $d$. Removing them one at a time and using Lemma~\ref{lem:insert},
\[
|I(W)|\ge\prod_{d}\Big((1+r)^{-8}\frac{r}{(1+dr)^2}\Big)\,|I(b_1\cdots b_n)| ,
\]
the product being over the inserted letters. Since $\log(1+dr)\le\log(1+d)+\log(1+r)$ and $\log(1+(D+2)r)\le\log(1+D)+\log(1+2r)$, we conclude that
\begin{equation}\label{eq:Theta}
|f(x)-f(y)|\ge e^{-\Theta_n}\,|I(b_1\cdots b_n)|,\qquad \Theta_n\le c_1+c_2\,(\ell_n+\Delta_{n+2}),
\end{equation}
where $c_1,c_2$ depend only on $r$ and $M$. By \eqref{eq:H}, $\Theta_n=o(n)$.

On the other hand, by Lemma~\ref{lem:prelim}(a) the points $x$ and $y$ lie in an interval of length $|I(b_1\cdots b_n)|$, so that $|x-y|\le|I(b_1\cdots b_n)|$; moreover, Lemma~\ref{lem:prelim}(c) gives
\[
\log\frac1{|I(b_1\cdots b_n)|}\ge n\log\Big(1+\frac1r\Big)-\log(1+r).
\]
Let $\varepsilon>0$. There is $n_\varepsilon$ such that $\Theta_n\le\varepsilon\log(1/|I(b_1\cdots b_n)|)$ for all $n\ge n_\varepsilon$ and all $b$; for such $n$, \eqref{eq:Theta} gives
\[
|f(x)-f(y)|\ge|I(b_1\cdots b_n)|^{1+\varepsilon}\ge|x-y|^{1+\varepsilon}.
\]
If $n<n_\varepsilon$, then $|f(x)-f(y)|\ge e^{-\Theta^*}|x-y|\ge e^{-\Theta^*}|x-y|^{1+\varepsilon}$, where $\Theta^*=\max_{n<n_\varepsilon}(c_1+c_2(\ell_n+\Delta_{n+2}))$. This proves \eqref{eq:holder} with $C_\varepsilon=e^{\Theta^*/(1+\varepsilon)}$.

\emph{Dimension.} By \eqref{eq:holder}, the map $f^{-1}:f(E_r(M))\to E_r(M)$ is H\"older continuous with exponent $1/(1+\varepsilon)$. Therefore $\dimH E_r(M)\le(1+\varepsilon)\dimH f(E_r(M))$ \cite[Proposition~3.3]{Falconer}, and $\varepsilon>0$ is arbitrary. \qed

\begin{remark}\label{rem:use}
In the applications we fix the target, construct for every $M\ge1$ an insertion rule satisfying \eqref{eq:H} with $f(E_r(M))$ contained in the target set, and conclude from Theorem~\ref{thm:insertion} and \eqref{eq:jarnik} that the target has Hausdorff dimension $\ge\sup_M\dimH E_r(M)=1$.
\end{remark}

\section{Proofs of Theorems~\ref{thm:sums}--\ref{thm:q} and Proposition~\ref{prop:liminf}}\label{sec:proofs}

\subsection{Notation and two sparse sequences}
Throughout this section $M\ge1$ is fixed, $x\in E_r(M)$ has digits $b_1,b_2,\ldots$, and $y=f(x)$ has digits $c_1,c_2,\ldots$; $S_N$, $L_N$, $q_N$ refer to $y$. For $N\ge1$ let $n=n(N)$ be the number of base digits $b_j$ among $c_1,\ldots,c_N$. Then
\begin{equation}\label{eq:nN}
n\le N\le n+\ell_n,\qquad\text{so}\qquad N/n(N)\to1\quad\text{if }\ell_n=o(n).
\end{equation}
The first $N$ digits of $y$ are $b_1,\ldots,b_n$, all letters of $\beta_1(x),\ldots,\beta_{n-1}(x)$, and possibly some letters of $\beta_n(x)$.

We use the sequences
\[
i^2\quad(i\ge1)\qquad\text{and}\qquad n_k=\lfloor e^{\sqrt k}\rfloor\quad(k\ge16).
\]
Since $e^{\sqrt{k+1}}-e^{\sqrt k}\ge e^{\sqrt k}/(2\sqrt{k+1})>6$ for $k\ge16$, the sequence $(n_k)_{k\ge16}$ is strictly increasing; moreover $n_{16}\ge54>e^e$, $n_{k+1}/n_k\to1$, and
\begin{equation}\label{eq:countk}
\#\{i:\ i^2\le n\}\le\sqrt n,\qquad \#\{k\ge16:\ n_k\le n\}\le(\log(n+1))^2 .
\end{equation}
In all constructions below, $\beta_n(x)$ is empty unless $n$ is a square or $n=n_k$ for some $k$; it contains at most one letter if $n$ is a square, and at most one further letter if $n=n_k$. Hence, by \eqref{eq:countk}, $\ell_n\le\sqrt n+(\log(n+1))^2=o(n)$, and the condition $\Delta_n=o(n)$ of \eqref{eq:H} follows as soon as all inserted letters at positions $\le n$ are bounded by a fixed power of $n$:
if all inserted letters in $\beta_1,\ldots,\beta_n$ are at most $Cn^p$, then
\begin{equation}\label{eq:Lambda}
\Delta_n\le\big(\sqrt n+(\log(n+1))^2\big)\log(1+Cn^p)=o(n).
\end{equation}

When $\beta_{n_k}(x)$ contains a letter $\tau_k$ (the ``large digit'' of index $k$), we let $K=K(N)$ be the largest $k$ such that $\tau_k$ is among $c_1,\ldots,c_N$. Then $\tau_{K+1}$ comes after $c_N$, and therefore
\begin{equation}\label{eq:K}
n_K\le n(N)\le n_{K+1},\qquad\text{hence}\qquad \frac{n_K}{n(N)}\to1\ \text{ and }\ \frac{n_K}{N}\to1\quad(N\to\infty).
\end{equation}

\subsection{Proof of Theorem~\ref{thm:sums}}
\emph{$\gamma=0$.} If $x\in E_r(M)$, then $S_n(x)\le nM$, so $x\in A_r(0)$. By \eqref{eq:jarnik}, $\dimH A_r(0)=1$.

\emph{$0<\gamma<\infty$.} For $i\ge1$ put
\[
\varphi_i=\big\lfloor\gamma(i+1)^2\log\big((i+1)^2\big)\big\rfloor-\big\lfloor\gamma\,i^2\log(i^2)\big\rfloor\ \ge0,
\]
and let $\beta_{i^2}(x)=(\varphi_i)$, all other $\beta_n(x)$ being empty. Then $\sum_{i=1}^m\varphi_i=\lfloor2\gamma(m+1)^2\log(m+1)\rfloor$, and since
\[
(i+1)^2\log\big((i+1)^2\big)-i^2\log(i^2)=2(2i+1)\log(i+1)+2i^2\log(1+1/i)
\]
is at most $(2i+1)(2\log(i+1)+1)$, we have $\varphi_i\le\gamma(2i+1)(2\log(i+1)+1)+1\le C(i+1)^2$. By \eqref{eq:Lambda}, \eqref{eq:H} holds.

Let $N$ be large, $n=n(N)$ and $m=\lfloor\sqrt n\rfloor$. The inserted digits among $c_1,\ldots,c_N$ are $\varphi_1,\ldots,\varphi_{m-1}$ and possibly $\varphi_m$. Hence
\[
\lfloor2\gamma m^2\log m\rfloor\le S_N-\sum_{j\le n}b_j\le\lfloor2\gamma(m+1)^2\log(m+1)\rfloor .
\]
Since $m^2\le n<(m+1)^2$, both bounds equal $\gamma n\log n\,(1+o(1))$, while $\sum_{j\le n}b_j\le nM=o(n\log n)$. By \eqref{eq:nN}, $S_N=\gamma N\log N(1+o(1))$; also $L_N\le M+\max_{i\le m}\varphi_i=O(\sqrt n\log n)=o(N\log N)$. Therefore $f(E_r(M))\subset A_r(\gamma)$, and Remark~\ref{rem:use} gives $\dimH A_r(\gamma)=1$.

\emph{$\gamma=\infty$.} Let $\beta_{i^2}(x)=(i^3)$ and all other $\beta_n(x)$ empty. Then \eqref{eq:H} holds by \eqref{eq:Lambda}. With $m=\lfloor\sqrt{n(N)}\rfloor$ we get $S_N\ge\sum_{i<m}i^3\ge(m-1)^4/4$ and $L_N\le M+m^3$, so $(S_N-L_N)/(N\log N)\ge\big((m-1)^4/4-M-m^3\big)/(N\log N)\to\infty$ by \eqref{eq:nN}. Thus $f(E_r(M))\subset A_r(\infty)$. \qed

\subsection{Proof of Theorem~\ref{thm:wuxu}}
\emph{$\eta=0$.} If $x\in E_r(M)$, then $L_n\le M$, so $E_r(M)\subset\Lambda_r(0)$.

\emph{$0<\eta<\infty$.} For $k\ge16$ let $\tau_k=\lfloor\eta n_k/\log\log n_k\rfloor$, put $\beta_{n_k}(x)=(\tau_k)$, and let all other $\beta_n(x)$ be empty. Since $u\mapsto u/\log\log u$ is increasing for $u\ge e^e$, the sequence $(\tau_k)$ is nondecreasing, and $\tau_k\to\infty$. Condition \eqref{eq:H} holds by \eqref{eq:Lambda}.

Let $N$ be large and $K=K(N)$. Since the $\tau_j$ are nondecreasing and eventually larger than $M$, we have $L_N=\tau_K$. By \eqref{eq:K}, $n_K/N\to1$, hence also $\log\log N/\log\log n_K\to1$, and
\[
\frac{L_N\log\log N}{N}=\Big(\frac{\eta n_K}{\log\log n_K}+O(1)\Big)\frac{\log\log N}{N}\longrightarrow\eta .
\]
Thus $f(E_r(M))\subset\Lambda_r(\eta)$.

\emph{$\eta=\infty$.} Take $\tau_k=n_k^2$ instead. Then \eqref{eq:H} holds and $L_N\ge\tau_K=n_K^2$, so that $L_N\log\log N/N\to\infty$ by \eqref{eq:K}. \qed

\subsection{Proof of Theorem~\ref{thm:zhanglu}}
For $k\ge16$ let
\[
B_k=\Big\lfloor\frac{\alpha\,n_k^2}{4\log n_k\log\log n_k}\Big\rfloor\quad(0<\alpha<\infty),\qquad B_k=n_k^2\quad(\alpha=\infty).
\]
The function $u\mapsto u^2/(\log u\log\log u)$ is increasing for $u\ge e^e$, so $(B_k)$ is nondecreasing in both cases. Define the insertion rule as follows: if $n=i^2$ is a square, $\beta_n(x)$ begins with the letter $i^3$, unless $\alpha=\infty$; if $n=n_k$, $\beta_n(x)$ ends with the letter $B_k$, unless $\alpha=0$; all other $\beta_n(x)$ are empty. All inserted letters at positions $\le n$ are at most $Cn^2$, with $C$ depending only on $\alpha$, so \eqref{eq:H} holds by \eqref{eq:Lambda}. Let $N$ be large, $n=n(N)$ and $m=\lfloor\sqrt n\rfloor$.

\emph{The fillers.} If $\alpha<\infty$, the letters $i^3$ among the first $N$ digits contribute an amount $\Phi_N$ to $S_N$ with
\begin{equation}\label{eq:fill}
\frac{(m-1)^4}{4}\le\sum_{i<m}i^3\le\Phi_N\le\sum_{i\le m}i^3\le\frac{(m+1)^4}{4},\qquad\text{so}\qquad\Phi_N=\frac{n^2}{4}(1+o(1)),
\end{equation}
and each of them is at most $m^3\le n^{3/2}$.

\emph{The large digits.} Let $0<\alpha\le\infty$ and $K=K(N)$. We claim that
\begin{equation}\label{eq:prevB}
\sum_{16\le j<K}B_j=o\big(n^2\big)\ \ (\alpha<\infty),\qquad \sum_{16\le j<K}B_j=O\big(n^2\log n\big)\ \ (\alpha=\infty).
\end{equation}
Indeed, since $x\mapsto e^{2\sqrt x}$ is increasing and $\int_0^Xe^{2\sqrt x}\,\d x=\int_0^{\sqrt X}2ue^{2u}\,\d u\le\sqrt X\,e^{2\sqrt X}$,
\[
\sum_{j\le K}n_j^2\le\int_0^{K+1}e^{2\sqrt x}\,\d x\le\sqrt{K+1}\,e^{2\sqrt{K+1}}\le e^2\sqrt{K+1}\,(n_K+1)^2=O(n^2\log n),
\]
because $e^{2(\sqrt{K+1}-\sqrt K)}\le e^2$, $e^{\sqrt K}<n_K+1$ and $\sqrt{K+1}\le\log(n_K+1)+1$. This is the claim for $\alpha=\infty$. If $\alpha<\infty$, split the sum. For $j\le K/4$ we have $n_j\le e^{\sqrt K/2}<(n_K+1)^{1/2}$, hence $B_j\le\alpha(n_K+1)$, and there are at most $K\le(\log(n+1))^2$ such $j$; their contribution is $O(n\log^2n)$. For $K/4<j<K$ we have $\log n_j\ge\sqrt j-1\ge\frac{\sqrt K}2-1\ge\frac13\log n_K$ for $K$ large, and $\log\log n_j\ge\frac12\log\log n_K$, so that $B_j\le\frac{6\alpha}{4}\,n_j^2/(\log n_K\log\log n_K)$, and by the bound above their contribution is $O(n^2/\log\log n)$. This proves \eqref{eq:prevB}.

For $0<\alpha\le\infty$ and $N$ large, $B_K\ge cn_K^2/(\log n_K\log\log n_K)$ exceeds $M$ and $n^{3/2}$, so $L_N=B_K$, and by \eqref{eq:K}
\begin{equation}\label{eq:LN}
L_N=\frac{\alpha n^2}{4\log n\log\log n}(1+o(1))\quad(\alpha<\infty),\qquad L_N=n^2(1+o(1))\quad(\alpha=\infty).
\end{equation}

\emph{Conclusion for $0<\alpha<\infty$.} The digits counted in $S_N-L_N$ are the base digits (sum $\le nM$), the fillers (sum $\Phi_N$) and $B_j$, $j<K$. By \eqref{eq:fill} and \eqref{eq:prevB}, $S_N-L_N=\frac{n^2}4(1+o(1))$. Together with \eqref{eq:LN} and \eqref{eq:nN},
\[
\frac{L_N\log N\log\log N}{S_N-L_N}\longrightarrow\alpha .
\]

\emph{Conclusion for $\alpha=0$.} Now $L_N\le M+n^{3/2}$ and $S_N-L_N\ge\Phi_N-M-n^{3/2}=\frac{n^2}4(1+o(1))$, so the ratio tends to $0$.

\emph{Conclusion for $\alpha=\infty$.} Now there are no fillers, $0<S_N-L_N\le nM+\sum_{j<K}B_j=O(n^2\log n)$ for $N$ large, and by \eqref{eq:LN} the ratio is at least $c\log\log N\to\infty$.

In all cases $f(E_r(M))\subset Z_r(\alpha)$. \qed

\subsection{Proof of Theorem~\ref{thm:q}}
\emph{$\alpha=0$.} For $x\in E_r(M)$, $L_n\le M$ and $\log q_n\ge\lfloor n/2\rfloor\log(1+r)$ by Lemma~\ref{lem:prelim}(b), so $E_r(M)\subset J_r(0)$.

\emph{$\alpha=\infty$.} Insert $\tau_k=n_k^2$ after $b_{n_k}$, $k\ge16$. By Lemma~\ref{lem:prelim}(b), $\log q_N\le\sum_{i\le N}\log(1+(c_i+1)r)\le N\log(1+(M+1)r)+(\log(N+1))^2\log(1+(N^2+1)r)=O(N)$, while $L_N\ge n_K^2$, so the ratio tends to $\infty$ by \eqref{eq:K}.

\emph{$0<\alpha<\infty$.} Here the inserted digits depend on the preceding ones. Put $A=\log(1+(M+1)r)$. We define $\beta_n$ recursively: $\beta_n(x)$ is empty unless $n=n_k$ with $k\ge16$, and $\beta_{n_k}(x)=(\tau_k(x))$, where
\[
W_k(x)=b_1\beta_1(x)\cdots\beta_{n_k-1}(x)b_{n_k},\qquad Q_k(x)=\log q(W_k(x)),\qquad \tau_k(x)=\Big\lceil\frac{\alpha Q_k(x)}{\log\log n_k}\Big\rceil .
\]
Since $W_k(x)$ involves only $b_1,\ldots,b_{n_k}$ and $\tau_j(x)$, $j<k$, this is a well defined insertion rule.

\emph{Step 1: a priori bounds.} By Lemma~\ref{lem:prelim}(b), $Q_k\ge\lfloor n_k/2\rfloor\log(1+r)$, and $Q_j\le Q_k$ for $j\le k$, because $W_j$ is a prefix of $W_k$. We claim that there is $C$, depending on $r$, $M$ and $\alpha$, with
\begin{equation}\label{eq:Qbound}
Q_k(x)\le Cn_k\qquad\text{for all }k\ge16\text{ and }x\in E_r(M).
\end{equation}
By Lemma~\ref{lem:prelim}(b), $Q_k\le An_k+\sum_{16\le j<k}\log(1+(\tau_j+1)r)$, and $\tau_j\le\alpha Q_j+1$ since $\log\log n_j\ge1$. Choose $C\ge2A$ so large that $(\log(u+1))^2\log\big((\alpha C+3)(1+r)u\big)\le\frac C2u$ for all $u\ge54$. If \eqref{eq:Qbound} holds for all $j<k$, then $\log(1+(\tau_j+1)r)\le\log\big((\alpha Cn_k+3)(1+r)\big)\le\log\big((\alpha C+3)(1+r)n_k\big)$, and by \eqref{eq:countk}, $Q_k\le An_k+\frac C2n_k\le Cn_k$. This proves \eqref{eq:Qbound} by induction. Consequently $\tau_k\le\alpha Cn_k+1$, and \eqref{eq:H} holds by \eqref{eq:Lambda}.

\emph{Step 2: the denominators.} Let $N$ be large, $K=K(N)$, and $N_K=|W_K(x)|$. The digits $c_{N_K+1},\ldots,c_N$ are $\tau_K$ and at most $n_{K+1}-n_K$ base digits. Since $q_j(y)$ is nondecreasing in $j$, Lemma~\ref{lem:prelim}(b) gives
\[
Q_K\le\log q_N(y)\le Q_K+\log(1+(\tau_K+1)r)+(n_{K+1}-n_K)A .
\]
As $Q_K\ge cn_K$, $\log\tau_K=O(\log n_K)$ and $n_{K+1}-n_K=o(n_K)$, we obtain $\log q_N(y)=Q_K(1+o(1))$.

\emph{Step 3: the largest digit.} We have $\tau_K\ge\alpha Q_K/\log\log n_K\ge c'n_K/\log\log n_K$, which exceeds $M$ for $N$ large. Let $16\le j\le K$. If $n_j\ge\sqrt{n_K}$, then $\log\log n_j\ge\log\log n_K-\log2$ and $Q_j\le Q_K$, so $\tau_j\le\alpha Q_K/(\log\log n_K-\log2)+1=\tau_K(1+o(1))$. If $n_j<\sqrt{n_K}$, then $\tau_j\le\alpha C\sqrt{n_K}+1=o(\tau_K)$. Hence
\[
L_N=\max_{16\le j\le K}\tau_j=\tau_K(1+o(1))=\frac{\alpha Q_K}{\log\log n_K}(1+o(1)).
\]

\emph{Step 4: conclusion.} By \eqref{eq:K}, $\log\log N=\log\log n_K+o(1)$. Combining Steps 2 and 3,
\[
\frac{L_N\log\log N}{\log q_N}=\frac{\alpha Q_K}{\log\log n_K}\cdot\frac{\log\log n_K}{Q_K}\,(1+o(1))\longrightarrow\alpha .
\]
Hence $f(E_r(M))\subset J_r(\alpha)$, and Remark~\ref{rem:use} completes the proof. \qed

\subsection{Proof of Proposition~\ref{prop:liminf}}
The statement on Lebesgue measure follows from Theorem~\ref{thm:EP} and Proposition~\ref{prop:null}, because almost every $x$ lies in $\Lambda_r(1/\log(1+r),\infty)$ and the sets $\Lambda_r(\eta_1,\eta_2)$ are pairwise disjoint. For the dimension, the case $\eta_1=\eta_2$ is Theorem~\ref{thm:wuxu}, so let $\eta_1<\eta_2$. Let $\sigma_k=\eta_2$ if $\eta_2<\infty$ and $\sigma_k=\log k$ if $\eta_2=\infty$, and let $\rho_k=\sigma_k/\eta_1$ if $\eta_1>0$ and $\rho_k=k\sigma_k$ if $\eta_1=0$. Then $\sigma_k\to\eta_2$ and $\sigma_k/\rho_k\to\eta_1$, and there are $\rho>1$ and $k_0$ such that $\rho_k\ge\rho$ for $k\ge k_0$. Put $m_{k_0}=16$, and for $k\ge k_0$ let $m_{k+1}=\lceil\rho_km_k\rceil$ and $\tau_k=\lceil\sigma_km_k/\log\log m_k\rceil$. Let $\beta_{m_k}(x)=(\tau_k)$ for $k\ge k_0$, and let all other $\beta_n(x)$ be empty. Since $m_k\ge16\rho^{k-k_0}$ and $\tau_k\le m_k^2$ for large $k$, we have $\ell_n=O(\log n)$ and $\Delta_n=O((\log n)^2)$, so \eqref{eq:H} holds.

The sequence $(\tau_k)$ is nondecreasing and unbounded. For large $N$ let $K$ be the largest $k$ such that $\tau_k$ is among $c_1,\ldots,c_N$; then $L_N=\tau_K$ and $m_K\le n(N)\le m_{K+1}$. As $N$ runs from the position of $\tau_K$ to the position preceding $\tau_{K+1}$, the ratio $L_N\log\log N/N$ decreases, because $\log\log N/N$ is decreasing for $N\ge e^e$. By \eqref{eq:nN}, and since $\log\rho_k=o(\log m_k)$ implies $\log\log m_{K+1}\sim\log\log m_K$, the values of this ratio at these two positions are
\[
\sigma_K\,(1+o(1))\qquad\text{and}\qquad \sigma_K\,\frac{m_K}{m_{K+1}}\,(1+o(1))=\frac{\sigma_K}{\rho_K}\,(1+o(1)).
\]
It follows that the upper and lower limits of $L_N\log\log N/N$ are $\eta_2$ and $\eta_1$, so $f(E_r(M))\subset\Lambda_r(\eta_1,\eta_2)$, and Remark~\ref{rem:use} completes the proof. \qed

\section{The Erd\H{o}s--Philipp law and proof of Proposition~\ref{prop:null}}\label{sec:null}

Throughout this section $r>0$ is fixed, $G=G_r$, $c=1/\log(1+r)$, and $p(y)=G(a_1\ge y)$ for $y>0$. Since $G$ and $\lambda$ are equivalent, ``almost everywhere'' refers to either of them. As $T_r$ preserves $G$ and $a_{i+1}=a_1\circ T_r^i$, the digits form a stationary sequence under $G$. By \cite[Theorem~1.1]{T} this sequence is exponentially $\psi$-mixing: there are $D>0$ and $\varrho\in(0,1)$, depending only on $r$, such that
\begin{equation}\label{eq:psimix}
|G(A\cap B)-G(A)G(B)|\le D\varrho^{\,n}\,G(A)G(B)
\end{equation}
whenever $k,n\ge1$, $A\in\sigma(a_1,\ldots,a_k)$ and $B\in\sigma(a_{k+n},a_{k+n+1},\ldots)$.

\subsection{The largest of \texorpdfstring{$n$}{n} consecutive digits}

\begin{lemma}\label{lem:max}
\begin{enumerate}[label=\upshape(\alph*)]
\item $p(y)\le c/y$ for $y>0$, and $p(y)\ge(c/y)(1-C_1/y)$ for $y\ge1$, where $C_1=\frac32+\frac1r$.
\item Let $C_0>0$. As $n\to\infty$,
\[
G(L_n<z)=\exp\big(-np(z)+o(1)\big),
\]
uniformly in $z>0$ with $p(z)\le C_0\log\log n/n$.
\end{enumerate}
\end{lemma}

\begin{proof}
(a) Since the digits are integers, \cite[Lemma~2.3]{T} gives $p(y)=G(a_1\ge\lceil y\rceil)=c\log(1+u)$ with $u=r/(1+\lceil y\rceil r)$. As $y\le\lceil y\rceil<y+1$, we have $1/(y+1+1/r)\le u\le1/y$. The upper bound follows from $\log(1+u)\le u$. For $y\ge1$, the inequality $\log(1+u)\ge u(1-u/2)$ gives
\[
p(y)\ge\frac{c}{y+1+1/r}\Big(1-\frac1{2y}\Big)\ge\frac cy\Big(1-\frac{1+1/r}{y}\Big)\Big(1-\frac1{2y}\Big)\ge\frac cy\Big(1-\frac{C_1}y\Big).
\]

(b) Write $p=p(z)$, and let $m=\lceil\sqrt n\,\rceil$, $g=\lceil(\log n)^2\rceil$ and $k=\lfloor n/(m+g)\rfloor$. For $1\le i\le k$ let $J_i=\{(i-1)(m+g)+j:\ 1\le j\le m\}$ and $A_i=\{a_j<z\text{ for all }j\in J_i\}$, and let $H=\{1,\ldots,n\}\setminus\bigcup_iJ_i$. Then $km=n-|H|$ and $|H|\le kg+m+g\le ng/m+m+g$. The block $J_{i+1}$ begins $g+1$ indices after the end of $J_i$, so applying \eqref{eq:psimix} to $A_1\cap\cdots\cap A_i$ and $A_{i+1}$ for $i=1,\ldots,k-1$ gives
\[
(1-\psi)^{k-1}\prod_{i=1}^kG(A_i)\le G\Big(\bigcap_{i=1}^kA_i\Big)\le(1+\psi)^{k-1}\prod_{i=1}^kG(A_i),\qquad \psi=D\varrho^{\,g+1}.
\]
By stationarity, $G(A_i)=G(L_m<z)$, and by the Bonferroni inequalities and \eqref{eq:psimix},
\[
1-mp\le G(L_m<z)\le1-mp+\sum_{1\le s<t\le m}G(a_s\ge z,\ a_t\ge z)\le1-mp+Km^2p^2,
\]
where $K=1+D\varrho$.

Now let $n\to\infty$. Uniformly in $z$ with $p\le C_0\log\log n/n$, we have $mp\to0$, $\psi\to0$, $k\psi\le nD\varrho^{(\log n)^2}\to0$, $nmp^2\to0$ and $|H|p(\log n)^{C_0}\to0$, since $|H|=O(\sqrt n(\log n)^2)$. As $\{L_n<z\}\subset\bigcap_iA_i$, the upper bounds give
\[
\log G(L_n<z)\le k\psi-kmp+kKm^2p^2\le-np+k\psi+|H|p+Knmp^2=-np+o(1).
\]
Conversely, $\{L_n<z\}$ contains $\bigcap_iA_i\setminus\bigcup_{j\in H}\{a_j\ge z\}$. Using $\log(1-u)\ge-u-u^2\ge-2u$ for $0\le u\le\frac12$, we get for large $n$
\[
G(L_n<z)\ge(1-\psi)^{k-1}(1-mp)^k-|H|p\ge e^{-np-2k\psi-nmp^2}-|H|p .
\]
Since $e^{-np}\ge(\log n)^{-C_0}$, the term $|H|p$ is $o(e^{-np})$, and hence $G(L_n<z)\ge e^{-np-o(1)}$.
\end{proof}

In particular, for every $y>0$ part (a) gives $np(ny)\to c/y$, and part (b) with $C_0=1$ yields $G(L_n<ny)\to e^{-c/y}$, which is the analogue of Galambos's law mentioned in the introduction.

\subsection{Proof of Theorem~\ref{thm:EP}}

\emph{Lower bound.} Let $0<\varepsilon<\frac12$, $y_N=(1-\varepsilon)cN/\log\log N$ and $N_k=\lfloor(1+\varepsilon)^k\rfloor$. By Lemma~\ref{lem:max}(a), $p(y_N)\le2\log\log N/N$ and $Np(y_N)\ge(1-C_1/y_N)\log\log N/(1-\varepsilon)$, so Lemma~\ref{lem:max}(b) gives
\[
G(L_N<y_N)\le\exp\Big(-\frac{\log\log N}{1-\varepsilon}+o(1)\Big)=O\big((\log N)^{-1/(1-\varepsilon)}\big).
\]
Since $\log N_k\ge\frac k2\log(1+\varepsilon)$ for large $k$ and $1/(1-\varepsilon)>1$, the series $\sum_kG(L_{N_k}<y_{N_k})$ converges. By the Borel--Cantelli lemma, for almost every $x$ we have $L_{N_k}\ge y_{N_k}$ for all large $k$. For such $k$ and $N_k\le N<N_{k+1}$,
\[
\frac{L_N\log\log N}{N}\ge\frac{L_{N_k}\log\log N_k}{N_{k+1}}\ge(1-\varepsilon)c\,\frac{N_k}{N_{k+1}} .
\]
As $N_k/N_{k+1}\to1/(1+\varepsilon)$, the lower limit is at least $(1-\varepsilon)c/(1+\varepsilon)$; letting $\varepsilon\to0$ gives $\liminf_NL_N\log\log N/N\ge c$ almost everywhere.

\emph{Upper bound.} Let $0<\varepsilon<1$ and $\delta=\varepsilon/2$, and for $k\ge2$ let
\[
N_k=\big\lfloor e^{k^{1+\delta}}\big\rfloor,\qquad M_k=N_{k-1}+\big\lceil(\log N_k)^2\big\rceil,\qquad z_k=\frac{(1+\varepsilon)cN_k}{\log\log N_k} .
\]
Let $E_k$ be the event that $a_j<z_k$ for all $j$ with $M_k<j\le N_k$. By the mean value theorem, $k^{1+\delta}-(k-1)^{1+\delta}\ge k^\delta$ for large $k$; hence $N_{k-1}\le2e^{-k^\delta}N_k$, $M_k\le2N_{k-1}$, $n_k:=N_k-M_k\sim N_k$, and
\begin{equation}\label{eq:oldmax}
M_k(\log M_k)^2\le2N_{k-1}(\log N_k)^2\le4e^{-k^\delta}k^{2+2\delta}N_k=o(z_k).
\end{equation}

(i) By stationarity, $G(E_k)=G(L_{n_k}<z_k)$. By Lemma~\ref{lem:max}(a), $n_kp(z_k)\le N_kc/z_k=\log\log N_k/(1+\varepsilon)$, and $p(z_k)\le\log\log n_k/n_k$ for large $k$. Lemma~\ref{lem:max}(b) with $C_0=1$ gives
\[
G(E_k)\ge\exp\Big(-\frac{\log\log N_k}{1+\varepsilon}-o(1)\Big)\ge\frac12\,k^{-(1+\delta)/(1+\varepsilon)}
\]
for large $k$, since $\log N_k\le k^{1+\delta}$. As $(1+\delta)/(1+\varepsilon)<1$, we get $\sum_kG(E_k)=\infty$.

(ii) Let $k<l$. Then $E_k\in\sigma(a_1,\ldots,a_{N_k})$, $E_l\in\sigma(a_{M_l+1},a_{M_l+2},\ldots)$ and $M_l+1-N_k\ge(\log N_l)^2$, so \eqref{eq:psimix} gives $G(E_k\cap E_l)\le(1+\psi_l)G(E_k)G(E_l)$ with $\psi_l=D\varrho^{(\log N_l)^2}\to0$. Given $\eta>0$, choose $l_0$ such that $\psi_l\le\eta$ for $l\ge l_0$, and put $s_n=\sum_{k\le n}G(E_k)$. Then
\[
\sum_{k,l\le n}G(E_k\cap E_l)\le s_n+(1+\eta)s_n^2+l_0^2 ,
\]
and the Kochen--Stone lemma \cite{KochenStone1964} gives $G(\limsup_kE_k)\ge\limsup_ns_n^2/(s_n+(1+\eta)s_n^2+l_0^2)=1/(1+\eta)$. Since $\eta>0$ is arbitrary, almost every $x$ belongs to infinitely many $E_k$.

(iii) By Lemma~\ref{lem:max}(a) and stationarity, $\sum_{j\ge3}G(a_j\ge j(\log j)^2)\le\sum_{j\ge3}c/(j(\log j)^2)<\infty$. By the Borel--Cantelli lemma, for almost every $x$ there is $C(x)$ such that $a_j(x)\le C(x)+j(\log j)^2$ for all $j\ge1$, and then \eqref{eq:oldmax} gives $\max_{j\le M_k}a_j(x)<z_k$ for all large $k$.

By (ii) and (iii), for almost every $x$ there are infinitely many $k$ such that $x\in E_k$ and $\max_{j\le M_k}a_j(x)<z_k$, that is, $L_{N_k}(x)<z_k$; for these $k$, $L_{N_k}\log\log N_k/N_k<(1+\varepsilon)c$. Hence $\liminf_NL_N\log\log N/N\le(1+\varepsilon)c$ almost everywhere, and letting $\varepsilon\to0$ completes the proof. \qed

\subsection{Proof of Proposition~\ref{prop:null}}
We use the following fact, contained in the proof of the divergence part of Philipp's theorem on sums of digits \cite[Theorem~1.4]{T}, given in \cite[Section~6.1]{T}: if $a(n)>0$, $a(n)\to\infty$ and $\sum_n1/a(n)=\infty$, then
\begin{equation}\label{eq:KS}
\limsup_{n\to\infty}\frac{a_n(x)}{a(n)}=\infty\qquad\text{for almost every }x .
\end{equation}
(In \cite[Section~6.1]{T} this is proved by applying the Kochen--Stone lemma to the events $\{a_n\ge Ma(n)\}$, $M\in\N$; the assumption that $a(n)/n$ is nondecreasing, made in \cite[Theorem~1.4]{T}, is not used there.)

\emph{The ratios involving $L_n$.} Applying \eqref{eq:KS} with $a(n)=n/\log\log n$ ($n\ge16$), and using $\sum_n\log\log n/n=\infty$ and $L_n\ge a_n$, we get $\limsup_nL_n\log\log n/n=\infty$ almost everywhere, while the lower limit equals $c$ by Theorem~\ref{thm:EP}. By the Diamond--Vaaler law \cite[Theorem~1.3]{T}, $(S_n-L_n)/(n\log n)\to c$ almost everywhere, so that
\[
\frac{L_n\log n\log\log n}{S_n-L_n}=\frac1c\cdot\frac{L_n\log\log n}{n}\,(1+o(1)),
\]
and by the L\'evy-type theorem \cite[Theorem~8.1(ii)]{T}, $\log q_n/n\to\ell_r=-\Li(-r)/\log(1+r)=-c\Li(-r)$ almost everywhere. This proves the statements on lower and upper limits. In particular, almost everywhere none of the ratios $L_n\log\log n/n$, $L_n\log n\log\log n/(S_n-L_n)$ and $L_n\log\log n/\log q_n$ has a limit in $[0,\infty]$, so $\Lambda_r(\eta)$, $Z_r(\alpha)$ and $J_r(\alpha)$ are null for all $\eta,\alpha\in[0,\infty]$.

\emph{The sets $A_r(\gamma)$.} If $\gamma<\infty$, apply \eqref{eq:KS} with $a(n)=n\log n$: since $\sum_n1/(n\log n)=\infty$ and $S_n\ge a_n$, we get $\limsup_nS_n/(n\log n)=\infty$ almost everywhere (this also follows from \cite[Theorem~1.4]{T}), so $A_r(\gamma)$ is null. Finally let $U_n=\{S_n/(n\log n)>c+1\}$. The indicator of $A_r(\infty)\cap U_n$ tends to the indicator of $A_r(\infty)$ pointwise, so $G(U_n)\ge G(A_r(\infty)\cap U_n)\to G(A_r(\infty))$. By Khinchin's weak law \cite[Theorem~1.2]{T}, $G(U_n)\to0$. Therefore $G(A_r(\infty))=0$. \qed

\section{Remarks and open problems}\label{sec:concl}

\subsection{Faster growth of the digit sums}
Theorem~\ref{thm:sums} concerns the growth rate $n\log n$ of $S_n$. For faster rates $\phi(n)$ we consider
\[
E_{r,\phi}=\left\{x\in\Omega_r:\ \frac{S_n(x)}{\phi(n)}\to1\right\}.
\]
For regular continued fractions, these sets have full Hausdorff dimension if $\phi(n)=n^a$ with $a>1$ or $\phi(n)=\exp(n^\gamma)$ with $0<\gamma<\frac12$ \cite{WuXu2}, and dimension $\frac12$ if $\phi(n)=\exp(n^\gamma)$ with $\gamma\ge\frac12$ \cite{Xu08,LiaoRams}. Thus the dimension drops from $1$ to $\frac12$ at $\gamma=\frac12$.

Together with the case of doubly exponential growth, these results extend to every $r>0$:
\[
\dimH E_{r,\phi}=
\begin{cases}
1 & \text{for } \phi(n)=n^a\ (a>1) \text{ and } \phi(n)=\exp(n^\gamma),\ 0<\gamma<\frac12,\\[2pt]
\frac12 & \text{for } \phi(n)=\exp(n^\gamma),\ \gamma\ge\frac12,\\[2pt]
\frac1{b+1} & \text{for } \phi(n)=\exp(b^n),\ b>1.
\end{cases}
\]
For $\phi(n)=n^a$ this follows from Theorem~\ref{thm:insertion}, by inserting the digits $\lfloor(i+1)^{2a}\rfloor-\lfloor i^{2a}\rfloor$ after the positions $i^2$, as in the proof of Theorem~\ref{thm:sums}. The other cases follow from the results of Liao and Rams on $d$-decaying Gauss-like iterated function systems \cite{LR22} and, for $\gamma=\frac12$, of Zhang \cite{Zhang20}. Indeed, the maps $u_{i-1}$, $i\ge1$, form such a system with $d=2$, since $|u_k'(t)|=r/(1+kr+rt)^2$ and, by Lemma~\ref{lem:prelim}(c), long compositions are uniform contractions and the distortion is bounded. Moreover, $S_n$ differs by $n$ from the Birkhoff sum of the potential $j\mapsto j$ considered in \cite{LR22}. (For doubly exponential growth, \cite{LR22} corrects the formula announced in \cite[Theorem~4.1]{LiaoRams}. For $d=2$ it gives $1/(b+1)$.)

The threshold $\gamma=\frac12$ is also the point where condition \eqref{eq:H} breaks down. For $\phi(n)=\exp(n^\gamma)$, the inserted digits near position $n$ must have size about $\exp(n^\gamma)$, and the gaps between consecutive insertion positions must be $o(n^{1-\gamma})$. Hence at least of order $n^\gamma$ digits are inserted among the first $n$ positions, and $\Delta_n$ is at least of order $n^{2\gamma}$, which is $o(n)$ only if $\gamma<\frac12$.

\subsection{Open problems}
\begin{enumerate}[label=(\arabic*)]
\item Proposition~\ref{prop:liminf} treats the lower and upper limits of $L_n\log\log n/n$. Do the analogous sets for the ratios in Theorems~\ref{thm:sums}, \ref{thm:zhanglu} and~\ref{thm:q} also have full Hausdorff dimension? We expect that the insertion rules of Section~\ref{sec:proofs} can be modified as in the proof of Proposition~\ref{prop:liminf}; the difficulty is that the inserted large digits also change the denominators $S_n-L_n$ and $\log q_n$.
\item Theorems~\ref{thm:sums}--\ref{thm:q} prescribe one ratio at a time. Which combinations of limits of the four ratios can be prescribed simultaneously, and do the corresponding sets have full Hausdorff dimension? Not all combinations are possible: for instance, if $S_n/(n\log n)\to\gamma\in(0,\infty)$ and $L_n\log\log n/n\to\eta<\infty$, then $L_n\log n\log\log n/(S_n-L_n)\to\eta/\gamma$.
\end{enumerate}

\section*{Statements and Declarations}

\noindent\textbf{Funding.} No funding was received for conducting this study.

\smallskip
\noindent\textbf{Competing Interests.} The author has no competing interests to declare that are relevant to the content of this article.

\smallskip
\noindent\textbf{Data Availability.} Data sharing is not applicable to this article as no datasets were generated or analyzed.


\begin{thebibliography}{99}

\bibitem{DiamondVaaler}
H.~G. Diamond and J.~D. Vaaler,
Estimates for partial sums of continued fraction partial quotients,
\emph{Pacific J. Math.} \textbf{122} (1986), 73--82.

\bibitem{Falconer}
K.~J. Falconer,
\emph{Fractal Geometry: Mathematical Foundations and Applications}, 2nd ed.,
John Wiley \& Sons, Chichester, 2003.

\bibitem{Sanchez}
J. Fern\'andez S\'anchez, J. L\'opez-Salazar Codes, J.~B. Seoane Sep\'ulveda and W. Trutschnig,
\emph{Generalized Notions of Continued Fractions: Ergodicity and Number Theoretic Applications},
Monographs and Research Notes in Mathematics, CRC Press, Boca Raton, FL, 2023.

\bibitem{Galambos72}
J. Galambos,
The distribution of the largest coefficient in continued fraction expansions,
\emph{Quart. J. Math. Oxford Ser. (2)} \textbf{23} (1972), 147--151.

\bibitem{KochenStone1964}
S. Kochen and C. Stone,
A note on the Borel--Cantelli lemma,
\emph{Illinois J. Math.} \textbf{8} (1964), 248--251.

\bibitem{LiaoRams}
L. Liao and M. Rams,
Subexponentially increasing sums of partial quotients in continued fraction expansions,
\emph{Math. Proc. Cambridge Philos. Soc.} \textbf{160} (2016), 401--412.

\bibitem{LR22}
L. Liao and M. Rams,
Big Birkhoff sums in $d$-decaying Gauss like iterated function systems,
\emph{Studia Math.} \textbf{264} (2022), 1--25.

\bibitem{Philipp76}
W. Philipp,
A conjecture of Erd\H{o}s on continued fractions,
\emph{Acta Arith.} \textbf{28} (1976), 379--386.

\bibitem{RS}
A. Rusu and G.~I. Sebe,
Hausdorff dimension of growth rate level sets in $\theta$-expansions,
\emph{Discrete Contin. Dyn. Syst. Ser. S} \textbf{32} (2027), 46--61.

\bibitem{SLS-JGA}
G.~I. Sebe, D. Lascu and B. Selmi,
The Hausdorff dimension of the sets of irrationals with prescribed relative growth rates,
\emph{J. Geom. Anal.} \textbf{35} (2025), no.~1, Paper No.~33.

\bibitem{SLS-PM}
G.~I. Sebe, D. Lascu and B. Selmi,
On the fractal dimension and structure of exceptional sets in $\vartheta$-expansions,
\emph{Port. Math.}, published online first (2025), \url{https://doi.org/10.4171/pm/2154}.

\bibitem{SLS-EV}
G.~I. Sebe, D. Lascu and B. Selmi,
On the extreme value behavior of $\vartheta$-expansions,
preprint, arXiv:2309.12654.

\bibitem{Takahasi}
H. Takahasi,
The distribution of the largest digit for parabolic iterated function systems of the interval,
\emph{J. Fractal Geom.}, published online first (2026), \url{https://doi.org/10.4171/JFG/172}.

\bibitem{T1}
A.~I. Toma and G.~I. Sebe,
Hausdorff dimension of sets with bounded or large digits in $r$-generalized continued fractions,
preprint, 2026.

\bibitem{TS1}
A.~I. Toma and G.~I. Sebe,
Metrical theory of $r$-generalized continued fractions: Gauss--Kuzmin-type results,
submitted, 2026.

\bibitem{T}
A.~I. Toma and G.~I. Sebe,
Mixing properties and limit theorems for digit sums of $r$-generalized continued fractions,
submitted, 2026.

\bibitem{WuXu}
J. Wu and J. Xu,
The distribution of the largest digit in continued fraction expansions,
\emph{Math. Proc. Cambridge Philos. Soc.} \textbf{146} (2009), 207--212.

\bibitem{WuXu2}
J. Wu and J. Xu,
On the distribution for sums of partial quotients in continued fraction expansions,
\emph{Nonlinearity} \textbf{24} (2011), 1177--1187.

\bibitem{Xu08}
J. Xu,
On sums of partial quotients in continued fraction expansions,
\emph{Nonlinearity} \textbf{21} (2008), 2113--2120.

\bibitem{Zhang20}
M. Zhang,
A remark on big Birkhoff sums in $d$-decaying Gauss like iterated function systems,
\emph{J. Math. Anal. Appl.} \textbf{491} (2020), no.~2, Paper No.~124350.

\bibitem{ZhangLu}
Z. Zhang and M. L\"u,
The relative growth rate for the largest partial quotient to the sum of partial quotients in continued fractions,
\emph{J. Number Theory} \textbf{163} (2016), 482--492.

\end{thebibliography}
\end{document}